\documentclass[11pt]{amsart}
\usepackage[margin=1.4in]{geometry}
\usepackage{amssymb}
\usepackage{microtype}
\usepackage[hidelinks]{hyperref}
\hypersetup{pdftitle={A stable Bernstein theorem for one-ended CMC hypersurfaces in hyperbolic four-space},
  pdfauthor={Han Hong and Yiyue Zhang},
  pdfkeywords={weak stability, constant mean curvature, hyperbolic space, horosphere, Green function}}

\numberwithin{equation}{section}
\newtheorem{theorem}{Theorem}[section]
\newtheorem{lemma}[theorem]{Lemma}
\newtheorem{proposition}[theorem]{Proposition}

\theoremstyle{remark}
\newtheorem{remark}[theorem]{Remark}

\DeclareMathOperator{\Vol}{Vol}
\newcommand{\arxiv}[1]{\href{https://arxiv.org/abs/#1}{arXiv:#1}}
\newcommand{\Ric}{\operatorname{Ric}}

\newcommand{\dd}{\,\mathrm{d}}
\newcommand{\dV}{\,\mathrm{d}V_g}
\newcommand{\HH}{\mathbb H}
\newcommand{\RR}{\mathbb R}
\newcommand{\Sphere}{\mathbb S}
\newcommand{\tr}{\operatorname{tr}}
\newcommand{\Div}{\operatorname{div}}
\newcommand{\ip}[2]{\langle #1,#2\rangle}
\newcommand{\bn}{\overline\nabla}

\allowdisplaybreaks[1]
\begin{document}
\title[One-ended CMC hypersurfaces in hyperbolic four-space]
{Stable Bernstein theorem in hyperbolic space $\HH^4$}
\author{Han Hong}
\address{Department of Mathematics and Statistics, Beijing Jiaotong University,
Beijing 100044, China}
\email{hanhong@bjtu.edu.cn}
\author{Yiyue Zhang}
\address{Beijing Institute of Mathematical Sciences and Applications,
Beijing 101408, China}
\email{zhangyiyue@bimsa.cn}
\date{}
\makeatletter
\@ifundefined{subjclassname@2020}{%
  \@namedef{subjclassname@2020}{\textup{2020} Mathematics Subject Classification}}{}
\makeatother

\begin{abstract}
We prove that every complete noncompact weakly stable
hypersurface of constant mean curvature one in hyperbolic space $\HH^4$
with exactly one end is a horosphere. The one-end and dimension assumptions are both sharp.
\end{abstract}
\maketitle

\section{Introduction}\label{sec:intro}

The stable Bernstein problem asks whether a complete, connected,
orientable stable minimal hypersurface in $\RR^{n+1}$ must be a
hyperplane. In dimension two, do Carmo and Peng \cite{CarmoPeng},
Fischer-Colbrie and Schoen \cite{FCS}, and Pogorelov \cite{Pogorelov}
independently proved that the answer is yes. Chodosh and Li \cite{CL}
settled the case $n=3$. For other proofs, see
\cite{CLAnisotropic,CMR,CCMMR,HW,Lynch}. The cases $n=4,5,6$ were resolved by
Chodosh, Li, Minter and Stryker \cite{CLMS}, Mazet \cite{Mazet}, and
Hong, Li and Wang \cite{HLW}, respectively. For $n\ge7$ there are
smooth nonflat area-minimizing examples, by the work of Bombieri,
De Giorgi and Giusti \cite{BDG} and Hardt and Simon \cite{HardtSimon}.

There is a natural analogue of this question in hyperbolic space.
Let $F\colon M^n\to\HH^{n+1}$ be a complete noncompact hypersurface of constant
mean curvature (CMC), where the ambient sectional curvature is $-1$.
Throughout the paper we assume that $M$ is connected.
We use the \emph{averaged mean curvature}
\begin{equation*}
 H=\frac{1}{n}\tr_g A,\qquad A(X)=\bn_X\nu,
 \qquad \mathring{A}=A-HI,
\end{equation*}
and choose the local unit normal $\nu$ so that $H\ge0$. When $H>0$,
the mean curvature vector never vanishes, so this choice of $\nu$ is
global. Since $\overline{\Ric}(\nu,\nu)=-n$, strong stability means that
\begin{equation}\label{eq:stability}
 \int_M\bigl(|\mathring{A}|^2+n(H^2-1)\bigr)\varphi^2
 \le \int_M|\nabla\varphi|^2
 \qquad\text{for all }\varphi\in C^\infty_c(M).
\end{equation}
Weak stability requires \eqref{eq:stability} only when
$\int_M\varphi=0$. At $H=1$ the constant term vanishes. Thus
\eqref{eq:stability} takes the form of the stability inequality for
a Euclidean minimal hypersurface, with $\mathring{A}$ in place of $A$. Notice that a complete totally umbilical hypersurface
with $H=1$ is a horosphere. By the graphical Bernstein theorem of
do Carmo and Lawson \cite{CarmoLawson}, a CMC hypersurface in
$\HH^{n+1}$ that is an entire geodesic graph over a horosphere is
itself a horosphere. This leads to the question of whether
stability forces $\mathring{A}$ to vanish.

In $\HH^3$, da Silveira \cite[Theorem 1.4]{Silveira} proved that a
complete noncompact weakly stable CMC surface with $H\ge1$ is a
horosphere. In higher dimensions much of the early progress concerned
the range $H>1$. Cheng \cite{Cheng} and Deng \cite{Deng} proved
compactness for finite-index CMC hypersurfaces in $\HH^4$ and
$\HH^5$ under quantitative lower bounds on $H$. In $\HH^4$, Hong
\cite[Theorem 1.1]{Hong} proved compactness for every $H>1$ under
the additional assumptions of finitely many ends and
$\dim H_c^1(M)<\infty$, and asked about horospherical rigidity under weak stability at
$H=1$. Chodosh \cite[\S13]{Chodosh} also posed the hyperbolic stable Bernstein
question for $H\ge1$ in arbitrary dimension. Further compactness
results for large $H$ were obtained by Miranda \cite{Miranda} and
Wang \cite{WangIndex}.

The situation at $H=1$ changes already in $\HH^4$. For every $n\ge3$,
Wang \cite{Wang} found strongly stable, properly embedded rotational
hypersurfaces in $\HH^{n+1}$ with $H=1$ and topology
$\RR\times\Sphere^{n-1}$. They are nowhere umbilical and have two
ends. Around the same time, Gaia, Mazzeo and Miranda \cite{Gaia} constructed
strongly stable, properly embedded examples with infinitely many
ends for every $H$ in a neighborhood of $1$. These two papers show that
the higher-dimensional analogue of da Silveira's result fails in
$\HH^{n+1}$ for every $n\ge3$. Both constructions, however, yield
families of examples with more than one end.

This raises a question in the first dimension where the examples
occur. \emph{Does a single end force a weakly stable CMC
$1$-hypersurface in $\HH^4$ to be a horosphere?} We give an affirmative
answer to this \textit{topologically restricted} hyperbolic Bernstein problem in $\HH^4$.

\begin{theorem}\label{thm:main}
Let $F\colon M^3\to\HH^4$ be a complete noncompact weakly stable
immersion with constant mean curvature $H=1$. If $M$ has exactly
one end, then $F(M)$ is a horosphere in $\HH^4$.
\end{theorem}

 We impose no assumptions on the
topology of the compact part, the volume growth or the embeddedness
of the immersion. In view of Wang's two-ended examples \cite{Wang}, the conclusion fails if one
allows even one more end.

The dimension in Theorem~\ref{thm:main} is also sharp, as the
following result shows.

\begin{theorem}\label{thm:higher}
For every $n\ge4$, there exists a complete, properly embedded, strongly
stable hypersurface $M^n\subset\HH^{n+1}$ with constant mean curvature
$H=1$ that is diffeomorphic to $\RR^n$ and is not a horosphere.
In particular, $M$ has exactly one end.
\end{theorem}

For every $n\ge7$, Wang's tube construction \cite[Proposition~7.2]{WangIndex}
also yields one-ended, strongly stable hypersurfaces with $H=1$ and
topology $\HH^k\times\Sphere^m$. Indeed, in Wang's notation, take
$m=\lfloor(n-1)/2\rfloor$, $k=n-m$ and $\sigma=m^2/(k^2-m^2)$.
Then $H=1$ and his stability criterion reduces to
$m(k+1)^2\ge4k^2$, which holds for these choices.
The examples in Theorem~\ref{thm:higher} are contractible and exist
already in $\HH^5$.

In Section~\ref{sec:higher} we construct these hypersurfaces as graphs
in a horizontal direction in the upper half-space model. Rotations
and dilations reduce the equation $H=1$ to an ordinary differential
equation. The condition $n\ge4$ allows us to extend the solution to
all radii. Horizontal translations give a positive Jacobi function
and hence strong stability.

\subsection{Outline of the proof of Theorem~\ref{thm:main}}
We first remove the zero-integral constraint in the definition of weak stability.
Since the hypersurface has infinite volume, we can correct the integral
of a test function outside its support at arbitrarily small Dirichlet
energy. This step is independent of the number of ends.

Let $G$ be the minimal positive Green function with one pole.
Following the approach of Chodosh and Li \cite{CL}, we seek a
uniform bound on the integral of the Gauss curvature of a regular
level of $G$. A single end makes the region $\{G<s\}$ connected.
The pole keeps $\{G>s\}$ connected. These two facts alone do not
ensure that the level is connected. We prove that every closed,
connected, orientable embedded surface in $M$ separates $M$.
Otherwise weighted area minimization produces a complete stable
surface for the density $f/\cosh r$, where $f$ is a positive Jacobi
function and $r$ is the ambient distance to a fixed point. Two
estimates for its second variation rule out such a surface. The
regular Green levels are therefore connected, and Gauss--Bonnet
gives the upper bound $4\pi$.

The Gauss equation gives $R_g=-|\mathring{A}|^2$, as for a minimal hypersurface
in $\RR^4$. This identity lets us combine the Bochner formula for
$-\log G$ with stability. We obtain uniform integral estimates on the
regions $\{s<-\log G<s+1\}$ for all sufficiently large $s$.
To turn these intrinsic estimates into
information about the immersion, we measure the deviation of the
normal from the outward radial direction by
\begin{equation*}
 \beta=1-\nu(\log\cosh r).
\end{equation*}
Two powers of $\beta$ yield a weighted inequality to which we apply
cutoffs constructed from $G$. It follows that $\beta$ tends to zero
at infinity and that the immersion is proper.

In the ball model of $\HH^4$, we show that the closure of $F(M)$
meets the boundary sphere at exactly one point. We then choose
upper half-space coordinates that place this point at infinity.
Using $\beta\to0$ and the fact that $M$ has only one end, we show
that outside a compact set the hypersurface is a single graph
$z=z(\xi)$ over the exterior of a ball in $\RR^3$. The equation
$H=1$ implies that the graph lies between two horizontal planes
$z=c$ and $z=C$, where $0<c<C$. With these height bounds, we can
cut off the test function in the stability inequality on the annulus
$R<|\xi|<2R$ with an error of at most $C/R$. Letting $R\to\infty$
gives $\mathring{A}\equiv0$, so $F(M)$ is a horosphere.

\subsection*{Acknowledgments}
The first author is supported by the Fundamental Research Funds for the
Central Universities (grant no.~YA26JBMC00040) and the National Natural
Science Foundation of China (grant no.~12401058).
The second author is supported by NSFC Grant No.\ 12501070 and the startup
fund from BIMSA.

\subsection*{AI disclosure}
Our results grew out of extensive discussions with AI.
In particular, AI suggested how to combine ideas from our earlier work
with recent advances on other problems. This insight was crucial to the proof. We also used AI
to help check calculations and references and to draft and revise the
manuscript. We have personally checked the mathematical arguments and
references and take full responsibility for the paper.

\section{Preliminaries}\label{sec:pre}

Unless stated otherwise, we work under the hypotheses of
Theorem~\ref{thm:main}. The one-end assumption will first enter in
the next section.
Using the induced metric $g$, we identify a symmetric endomorphism
with its associated bilinear form. For two such endomorphisms,
$\ip{S}{T}=\tr(ST)$. We use $\Delta=\Div\nabla$ and omit the
induced volume element when there is no ambiguity. The letter $C$ denotes
a positive constant which may change from line to line.

\subsection{The radial function and the Jacobi operator}
Since $A=I+\mathring{A}$ and $\tr \mathring{A}=0$, the Gauss and Codazzi equations imply
\begin{equation}\label{eq:gauss}
 \Ric=\mathring{A}-\mathring{A}^2,\qquad R_g=-|\mathring{A}|^2,\qquad \Div \mathring{A}=0.
\end{equation}
For any smooth ambient function $h$ satisfying
$\bn^2h=h\bar g$, we have
\begin{equation}\label{eq:static}
 \nabla^2h=(h-\nu(h))g-\nu(h)\mathring{A},\qquad
 \Delta h=3(h-\nu(h)).
\end{equation}
Differentiating $h-\nu(h)$ along $M$ and taking the divergence, we get
\begin{align}
 \nabla(h-\nu(h))&=-\mathring{A}\nabla h,\notag\\
 \Delta(h-\nu(h))&=-\ip{\mathring{A}}{\nabla^2h}=|\mathring{A}|^2\nu(h).
 \label{eq:dif}
\end{align}
In particular,
\begin{equation}\label{eq:jacobistatic}
 (\Delta+|\mathring{A}|^2)(h-\nu(h))=|\mathring{A}|^2h.
\end{equation}
We will use \eqref{eq:jacobistatic} again with a different choice of
$h$ at the end of the proof.

Fix $o\in\HH^4$. Until Section~\ref{sec:graph}, set
\begin{equation*}
 h=\cosh d_{\HH^4}(o,\cdot),\qquad
 \beta=1-\nu(\log h).
\end{equation*}
Then $\bn^2h=h\bar g$ and $|\bn h|^2=h^2-1$. In particular
$0<\beta<2$, and $\Delta h=3h\beta>0$ implies that a hypersurface
with constant mean curvature $1$ cannot be closed.
Splitting the ambient gradient of $\log h$ into its normal and tangential
parts and using \eqref{eq:static}, we obtain
\begin{align}
 |\nabla\log h|^2&=2\beta-\beta^2-h^{-2},\label{eq:gradb}\\
 \nabla^2\log h&=\beta g-(1-\beta)\mathring{A}-d\log h\otimes d\log h,\label{eq:hessb}\\
 \Delta\log h&=\beta+\beta^2+h^{-2}
 =\tfrac12|\nabla\log h|^2+\tfrac32(\beta^2+h^{-2}).\label{eq:db}
\end{align}
Since $h\beta=h-\nu(h)$, differentiating the product in
\eqref{eq:dif} gives
\begin{align}
 \nabla\beta&=-(\mathring{A}+\beta I)\nabla\log h,\label{eq:gradbeta}\\
 \Delta\beta+2\ip{\nabla\log h}{\nabla\beta}
 &=(1-\beta)|\mathring{A}|^2-3\beta^2.\label{eq:dbeta}
\end{align}

\begin{remark}\label{rem:beta}
It is not hard to see that
\begin{equation*}
 \beta=1-\tanh r\,\ip{\nu}{\partial_r}
      =(1-\tanh r)+\frac{\tanh r}{2}|\nu-\partial_r|^2 .
\end{equation*}
Both terms on the right are nonnegative. If $\beta\to0$ at infinity
on $M$, the first term forces $r\to\infty$, so $F$ is proper.
Since $\tanh r\to1$, the second term gives $|\nu-\partial_r|\to0$.
\end{remark}

\subsection{From weak to strong stability}
For complete noncompact CMC hypersurfaces in $\HH^{n+1}$, Barbosa
and B\'erard \cite[Theorems~4.1 and~4.2]{BB} proved that the weak and
strong Morse indices agree if $\Vol(B_{R+1}(p))\le C\Vol(B_R(p))$
for intrinsic balls centered at a fixed point $p$. In dimension two
they proved the same result without this growth assumption.
For $H=1$ and $n\ge2$, we give a direct proof that weak and strong
stability are equivalent without any volume growth assumption.

\begin{lemma}\label{lem:weak}
Let $n\ge2$ and let $F\colon M^n\to\HH^{n+1}$ be a complete noncompact
immersion with $H=1$. If $M$ is weakly stable, then
\begin{equation}\label{eq:stable}
 \int_M|\mathring{A}|^2\varphi^2\le\int_M|\nabla\varphi|^2
 \qquad\text{for every }\varphi\in C_c^\infty(M).
\end{equation}
\end{lemma}

\begin{proof}
Since $H=1$ and $\HH^{n+1}$ has bounded geometry, Frensel's theorem
\cite[Appendix, Theorem~1]{Frensel} gives $\Vol(M)=\infty$.
We can also see this directly. As above, $\Delta h=nh\beta$ and
$|\nabla\log h|\le|\bn\log h|=\sqrt{1-h^{-2}}<1$.
Thus $\beta>0$. In dimension $n$, the analogue of \eqref{eq:db} is
\begin{equation*}
 \Delta\log h=n\beta-|\nabla\log h|^2
 =(n-2)\beta+\beta^2+h^{-2}>0.
\end{equation*}
Fix $p\in M$. For $R>1$, take a nonnegative cutoff $\chi_R$ equal to
one on $B_R(p)$, supported in $B_{2R}(p)$, with $|\nabla\chi_R|\le 2/R$.
Then
\begin{equation*}
 0<\int_{B_1(p)}\Delta\log h
 \le\int_M\chi_R\Delta\log h
 =-\int_M\ip{\nabla\chi_R}{\nabla\log h}
 \le\frac{2}{R}\Vol(B_{2R}(p)),
\end{equation*}
so $\Vol(M)=\infty$.

Fix $\varphi\in C_c^\infty(M)$ and choose $r$ with
$\operatorname{supp}\varphi\subset B_r(p)$. For $R>r+1$, take
a Lipschitz cutoff $0\le\eta_R\le1$ equal to one on
$B_R(p)\setminus B_{r+1}(p)$, zero on $B_r(p)$ and outside
$B_{R+1}(p)$, with $|\nabla\eta_R|\le1$. Put
\begin{equation*}
 \psi_R=\frac{\eta_R^2}{\int_M\eta_R^2}.
\end{equation*}
Then $\int_M\psi_R=1$. Squaring the cutoff gives
\begin{equation*}
 \int_M|\nabla\psi_R|^2
 =\frac{4\int_M\eta_R^2|\nabla\eta_R|^2}{(\int_M\eta_R^2)^2}
 \le\frac{4}{\int_M\eta_R^2}\longrightarrow0 .
\end{equation*}
Let $a=\int_M\varphi$. Then $\varphi-a\psi_R$ has integral zero and is an
admissible test function in \eqref{eq:stability}. 
Since $\varphi$ and $\psi_R$ have disjoint supports, we obtain
\begin{align*}
 \int_M|\mathring{A}|^2\varphi^2
 &\le\int_M |\mathring{A}|^2(\varphi-a\psi_R)^2\\
 &\le\int_M|\nabla\varphi|^2+a^2\int_M|\nabla\psi_R|^2.
\end{align*}
Letting $R\to\infty$ proves \eqref{eq:stable}.
\end{proof}

We now apply Lemma~\ref{lem:weak} with $n=3$ in two forms.
First, testing \eqref{eq:stable}
with $\eta v$ and integrating the mixed term by parts gives
\begin{equation}\label{eq:product}
 \int_M\eta^2 v(\Delta+|\mathring{A}|^2)v\le\int_M v^2|\nabla\eta|^2
\end{equation}
for smooth $v$ and compactly supported Lipschitz $\eta$. Second,
there is a positive smooth function $f$ on $M$ satisfying (see \cite{FCS})
\begin{equation}\label{eq:jacobi}
 \Delta f+|\mathring{A}|^2 f=0.
\end{equation}

\subsection{Sobolev inequality and Green function}
We first record two geometric estimates. Strong stability from
Lemma~\ref{lem:weak} allows us to apply the curvature estimate
of Hong \cite[Lemma~3.6]{Hong} on a smooth compact
domain containing the closed intrinsic unit ball about any given
point in its interior. Thus
\begin{equation}\label{eq:curv}
 \sup_M|A|<\infty.
\end{equation}
In particular, \eqref{eq:gauss} gives a uniform lower Ricci bound.
We also have the homogeneous Sobolev inequality
\begin{equation}\label{eq:sob}
 \left(\int_M|\varphi|^6\right)^{1/3}\le C\int_M|\nabla\varphi|^2
 \qquad (\varphi\in C^\infty_c(M)).
\end{equation}
For completeness, write $g=u^4g_E$ in the upper half-space model,
where $u=y^{-1/2}$, $y$ is the height, and $g_E$ is the Euclidean
induced metric. Applying the Michael--Simon inequality \cite{MS} to
$|\zeta|^4$ and using the Cauchy--Schwarz inequality gives
\begin{equation*}
 \left(\int_M|\zeta|^6\dd V_E\right)^{1/3}
 \le C\int_M\left(|\nabla_E\zeta|^2+
       \tfrac34 H_E^2\zeta^2\right)\dd V_E,
\end{equation*}
where $H_E$ is the averaged Euclidean mean curvature. We have chosen
the coefficient $3/4$ by adjusting $C$.

Let $\nu_E=y^{-1}\nu$ be the Euclidean unit normal and set $a=\nu_E(y)$.
For any tangent vector $X$, we have $\bn_X\nu=yD_X\nu_E-aX$, where
$D$ is the Euclidean connection. Taking the trace gives $1=H=yH_E-a$.
Since $y$ is a Euclidean coordinate function,
\begin{equation*}
 \Delta_E y=-3H_Ea,\qquad |\nabla_E y|^2=1-a^2.
\end{equation*}
Hence
\begin{align*}
 \Delta_E u
 &=-\tfrac12 y^{-3/2}\Delta_E y
   +\tfrac34 y^{-5/2}|\nabla_E y|^2\\
 &=\tfrac34 y^{-5/2}(2ayH_E+1-a^2)
 =\tfrac34 y^{-5/2}(1+a)^2
 =\tfrac34 H_E^2u.
\end{align*}
Taking $\zeta=u\varphi$ and integrating by parts, we obtain
\begin{align*}
 \int_M|\nabla_E\zeta|^2\dd V_E
 &=\int_M\left(u^2|\nabla_E\varphi|^2
    +\ip{\nabla_E u}{\nabla_E(u\varphi^2)}_E\right)\dd V_E\\
 &=\int_M\left(u^2|\nabla_E\varphi|^2-u\varphi^2\Delta_E u\right)\dd V_E\\
 &=\int_M|\nabla\varphi|^2\dV
   -\tfrac34\int_M H_E^2\zeta^2\dd V_E.
\end{align*}
Here we used $g=u^4g_E$ and $\dd V_g=u^6\dd V_E$. Thus the terms
involving $H_E^2$ cancel. Since $\int_M|\zeta|^6\dd V_E
=\int_M|\varphi|^6\dV$, this proves \eqref{eq:sob}.
See also Case and Mengesha \cite{Case} for the sharp inequality.

For the intrinsic balls we deduce
\begin{equation}\label{eq:vol}
 \Vol B_r(p)\ge c r^3\qquad (p\in M,\ r>0).
\end{equation}
Indeed, a cutoff on $B_r(p)$ equal to one on $B_{r/2}(p)$ gives
$V(r/2)^{1/3}\le Cr^{-2}V(r)$, where $V(r)=\Vol B_r(p)$.
Iterating this inequality for $V(r)/r^3$ and using the Euclidean
small-ball limit proves \eqref{eq:vol}.

\begin{lemma}\label{lem:green}
For each $p\in M$ there is a minimal positive Green function $G$
with $-\Delta G=\delta_p$. It tends to zero at infinity and
$|\nabla\log G|$ is bounded outside a compact set. For every
regular value $a>0$,
\begin{equation}\label{eq:flux}
 \int_{\{G=a\}}|\nabla G|\dd\sigma=1 .
\end{equation}
\end{lemma}

\begin{proof}
By the Sobolev inequality \eqref{eq:sob}, $M$ is nonparabolic. Hence
for each $p\in M$ there exists a minimal positive Green function $G$
with pole at $p$.

Let $\Omega_j$ be a smooth exhaustion of $M$ by relatively compact
connected domains containing $p$. The Dirichlet Green functions $G_j$
on $\Omega_j$ with pole at $p$ increase to $G$.
For $a>0$, testing $-\Delta G_j=\delta_p$ with $\min\{G_j,a\}$ and
using \eqref{eq:sob} gives
\begin{equation*}
 a^2\Vol\{G_j>a\}^{1/3}
 \le\left(\int_{\Omega_j}\min\{G_j,a\}^6\right)^{1/3}
 \le C\int_{\{G_j<a\}}|\nabla G_j|^2=Ca.
\end{equation*}
Letting $j\to\infty$ gives $\Vol\{G>a\}\le Ca^{-3}$ for every $a>0$.

The Ricci lower bound and the Cheng--Yau gradient estimate \cite{CY} give
$|\nabla\log G|\le C_0$ outside $B_2(p)$. Suppose that $G$ does not
tend to zero at infinity. Then there exist $\varepsilon>0$ and a
sequence $x_i\to\infty$ such that $G(x_i)>\varepsilon$. Passing to a
subsequence, we may assume that the balls $B_1(x_i)$ are pairwise
disjoint and lie outside $B_2(p)$. For $x\in B_1(x_i)$, integrating
the gradient estimate along a minimizing geodesic from $x_i$ to $x$ gives
\begin{equation*}
 G(x)\ge G(x_i)e^{-C_0d(x_i,x)}>\varepsilon e^{-C_0}.
\end{equation*}
Thus all these balls lie in $\{G>a\}$ for $a=\varepsilon e^{-C_0}$.
By \eqref{eq:vol}, for every positive integer $N$ we have
\begin{equation*}
 Nc\le\sum_{i=1}^N\Vol B_1(x_i)\le\Vol\{G>a\}\le Ca^{-3}.
\end{equation*}
Letting $N\to\infty$ gives a contradiction. Hence $G\to0$ at infinity.

Finally, integrating the Green equation over the relatively compact
superlevel set $\{G>a\}$ gives \eqref{eq:flux}.
\end{proof}

\section{Separation and connected Green levels}\label{sec:sep}

We next derive a topological consequence of stability that holds
for any number of ends.

\begin{proposition}\label{prop:sep}
Let $F\colon M^3\to\HH^4$ be a complete noncompact weakly stable
immersion with $H=1$. Then every smooth, closed, connected, orientable
surface embedded in $M$ separates $M$.
\end{proposition}

By Lemma~\ref{lem:weak}, strong stability holds. We will minimize
weighted area with density $f/h$, where $f$ is a positive solution
of \eqref{eq:jacobi}. The choice of $h$ will allow us to cancel a
surface Laplacian in the second variation.

\begin{lemma}\label{lem:no}
There is no orientable surface $S$ immersed in $M$ that is complete
with respect to the metric induced by $g$ and is both stationary
and stable for the weighted area functional
\begin{equation*}
 \mathcal{A}(S):=\int_S \frac{f}{h}\dd A_g
\end{equation*}
under compactly supported variations. Variational conditions are understood locally,
even when $\mathcal{A}(S)$ is infinite.
\end{lemma}

\begin{proof}
Suppose that such a connected surface $S$ exists, then there exists
a global unit normal vector field $N$ in $M$.
Write $L(X,Y)=\ip{\nabla_XN}{Y}$, $H_S=\tfrac12\tr_S L$, and
$K$ for its Gauss curvature. Denote $\Phi=\log(f/h)$. The critical equation is $2H_S=-\partial_N\Phi$. The second variation formula gives
for every $v\in C_c^\infty(S)$,
\begin{equation*}
 \int_S e^\Phi|\nabla_S v|^2
 \ge\int_S e^\Phi\bigl(\Ric(N,N)+|L|^2-\nabla^2\Phi(N,N)\bigr)v^2.
\end{equation*}
By the trace formula and critical equation,
$\nabla^2\Phi(N,N)=\Delta\Phi-\Delta_S\Phi+4H_S^2$.
Taking $v=e^{-\Phi/2}\psi$, integrating the cross term and using
$\Delta\log f=-|\mathring{A}|^2-|\nabla\log f|^2$ gives
\begin{equation}\label{eq:weighted}
\begin{aligned}
 \int_S|\nabla_S\psi|^2
 &\ge\int_S\bigl(\Ric(N,N)+|L|^2-4H_S^2+|\mathring{A}|^2\bigr)\psi^2\\
 &\quad+\int_S\left(|\nabla\log f|^2+\Delta\log h+
    \tfrac12\Delta_S\Phi-\tfrac14|\nabla_S\Phi|^2\right)\psi^2.
\end{aligned}
\end{equation}
Splitting the derivatives in \eqref{eq:weighted} into tangential and
normal parts and using \eqref{eq:db} and $\Phi=\log(f/h)$ gives
\begin{align*}
 &|\nabla\log f|^2+\Delta\log h-\tfrac14|\nabla_S\Phi|^2\\
 &\quad=|\nabla_S\log f|^2+\tfrac12|\nabla_S\log h|^2
              -\tfrac14|\nabla_S\log f-\nabla_S\log h|^2\\
 &\qquad +(\partial_N\log f)^2+\tfrac12(\partial_N\log h)^2
              +\tfrac32(\beta^2+h^{-2})\\
 &\quad=\tfrac12|\nabla_S\log f|^2+\tfrac14|\nabla_S\log(fh)|^2\\
 &\qquad +(\partial_N\log f)^2+\tfrac12(\partial_N\log h)^2
              +\tfrac32(\beta^2+h^{-2}).
\end{align*}

\medskip
\noindent\textit{First estimate.}
The Gauss equation for $S\subset M$, \eqref{eq:gauss} and
$|L|^2\ge\tfrac12(\tr_S L)^2=2H_S^2$ give
\begin{align*}
 &\Ric(N,N)+|L|^2-4H_S^2+|\mathring{A}|^2\\
 &\quad=\left(-K-\tfrac12|\mathring{A}|^2+2H_S^2-\tfrac12|L|^2\right)
                +|L|^2-4H_S^2+|\mathring{A}|^2\\
 &\quad=-K+\tfrac12|\mathring{A}|^2+\tfrac12|L|^2-2H_S^2\\
 &\quad\ge -K+\tfrac12|\mathring{A}|^2-H_S^2.
\end{align*}
Since $2H_S=\partial_N\log h-\partial_N\log f$, we have
\begin{align*}
 &(\partial_N\log f)^2+\tfrac12(\partial_N\log h)^2-H_S^2\\
 &\quad=(\partial_N\log f)^2+\tfrac12(\partial_N\log h)^2
       -\tfrac14(\partial_N\log h-\partial_N\log f)^2\\
 &\quad=\tfrac12(\partial_N\log f)^2+
                 \tfrac14\bigl(\partial_N\log(fh)\bigr)^2.
\end{align*}
Combining these estimates with \eqref{eq:weighted} gives
\begin{align}
 \int_S|\nabla_S\psi|^2\notag
 &\quad\ge\int_S\left(-K+\tfrac12|\nabla_S\log f|^2+
     \tfrac14|\nabla_S\log(fh)|^2+\tfrac12\Delta_S\log(f/h)\right)\psi^2\notag\\
 &\qquad+\int_S\underbrace{\left(\tfrac12|\mathring{A}|^2+
        \tfrac32(\beta^2+h^{-2})\right)}_{\ge0}\psi^2\notag\\
 &\qquad+\int_S\underbrace{\left(\tfrac12(\partial_N\log f)^2+
       \tfrac14\bigl(\partial_N\log(fh)\bigr)^2\right)}_{\ge0}\psi^2\notag\\
 &\quad\ge\int_S\left(-K+\tfrac12|\nabla_S\log f|^2+
     \tfrac14|\nabla_S\log(fh)|^2+\tfrac12\Delta_S\log(f/h)\right)\psi^2.
 \label{eq:Sgauss}
\end{align}

\medskip
\noindent\textit{Second estimate.}
Trace \eqref{eq:hessb} over $S$ and use \eqref{eq:gradb} to get
\begin{equation*}
 \Delta_S\log h=\beta^2+h^{-2}+(\partial_N\log h)^2+
      (1-\beta)\mathring{A}(N,N)-2H_S\partial_N\log h .
\end{equation*}
Substituting this expression into $\Ric(N,N)=\mathring{A}(N,N)-|\mathring{A} N|^2$ yields
\begin{align*}
 \Ric(N,N)&=\Delta_S\log h-(\beta^2+h^{-2})-(\partial_N\log h)^2\\
 &\quad+2H_S\partial_N\log h+\beta \mathring{A}(N,N)-|\mathring{A} N|^2 .
\end{align*}
Substituting $\Ric(N,N)$ into \eqref{eq:weighted} and using
\eqref{eq:db}, we obtain
\begin{align*}
 &\int_S|\nabla_S\psi|^2
 \ge\int_S\left(\tfrac12|\nabla_S\log f|^2+
                      \tfrac14|\nabla_S\log(fh)|^2\right)\psi^2\\
 &\qquad+\int_S\left(\Delta_S\log h+\tfrac12\Delta_S\Phi\right)\psi^2\\
 &\qquad+\int_S\left(|\mathring{A}|^2-|\mathring{A} N|^2+\beta \mathring{A}(N,N)
       +\tfrac12\beta^2+\tfrac12 h^{-2}\right)\psi^2\\
 &\qquad+\int_S\Bigl[|L|^2-4H_S^2
       +\underbrace{(\partial_N\log f)^2+\tfrac12(\partial_N\log h)^2}
                   _{\text{from }|\nabla\log f|^2+\Delta\log h}
       \ \underbrace{-(\partial_N\log h)^2+2H_S\partial_N\log h}
                   _{\text{from }\Ric(N,N)}\Bigr]\psi^2.
\end{align*}
In the second integral on the right, $\Phi=\log f-\log h$ gives
\begin{equation*}
 \Delta_S\log h+\tfrac12\Delta_S\Phi
 =\Delta_S\log h+\tfrac12(\Delta_S\log f-\Delta_S\log h)
 =\tfrac12\Delta_S\log(fh).
\end{equation*}
The Cauchy--Schwarz inequality gives
$
 |\mathring{A}|^2-|\mathring{A} N|^2
 \ge\tfrac12 \mathring{A}(N,N)^2.
$
Thus
\begin{align*}
 &|\mathring{A}|^2-|\mathring{A} N|^2+\beta \mathring{A}(N,N)+\tfrac12\beta^2+\tfrac12 h^{-2}\\
 &\quad\ge\tfrac12 \mathring{A}(N,N)^2+\beta \mathring{A}(N,N)+\tfrac12\beta^2+\tfrac12 h^{-2}\\
 &\quad\ge\tfrac12 h^{-2}.
\end{align*}
In the last integral, we use $|L|^2\ge 2H_S^2$ and then
$2H_S=\partial_N\log h-\partial_N\log f$ to obtain
\begin{align*}
 &|L|^2-4H_S^2+(\partial_N\log f)^2-\tfrac12(\partial_N\log h)^2
          +2H_S\partial_N\log h\\
 &\quad\ge (\partial_N\log f)^2-\tfrac12(\partial_N\log h)^2
          +2H_S\partial_N\log h-2H_S^2\\
 &\quad=(\partial_N\log f)^2-\tfrac12(\partial_N\log h-2H_S)^2\\
 &\quad=\tfrac12(\partial_N\log f)^2\ge0.
\end{align*}
Combining these estimates gives
\begin{equation}\label{eq:Shess}
 \int_S|\nabla_S\psi|^2
 \ge\int_S\left(\tfrac12 h^{-2}+\tfrac12|\nabla_S\log f|^2+
     \tfrac14|\nabla_S\log(fh)|^2+\tfrac12\Delta_S\log(fh)\right)\psi^2.
\end{equation}
Integrating by parts in \eqref{eq:Shess} and completing the square in
$\tfrac12\psi\nabla_S\log(fh)-\nabla_S\psi$ gives
\begin{equation}\label{eq:Scutoff}
 \tfrac12\int_S h^{-2}\psi^2\le 2\int_S|\nabla_S\psi|^2 .
\end{equation}

\medskip
\noindent\textit{Conclusion.}
If $S$ is compact, taking $\psi=1$ in \eqref{eq:Scutoff} contradicts $h^{-2}>0$.

Suppose now that $S$ is noncompact. We average \eqref{eq:Sgauss} and
\eqref{eq:Shess} and integrate by parts to obtain
\begin{align*}
 \int_S|\nabla_S\psi|^2
 &\ge \int_S\left(-\tfrac12K\psi^2+\tfrac12|\nabla_S\log f|^2\psi^2
       -\psi\ip{\nabla_S\log f}{\nabla_S\psi}\right)\\
 &\ge -\tfrac12\int_S K\psi^2-\tfrac12\int_S|\nabla_S\psi|^2 .
\end{align*}
Thus $-\Delta_S+K/3$ is nonnegative.
The theorem of B\'erard and Castillon \cite[Theorem 1.1]{BC}
applies since $1/3>1/4$. It gives at most quadratic intrinsic area
growth. Hence there are compactly supported Lipschitz functions
$\psi_R$ equal to one on $B_R^S$ with
$\int_S|\nabla_S\psi_R|^2\to0$. Indeed, let them decrease linearly
in the logarithm of distance from radius $R$ to $R^2$. Summing over
annuli gives an energy bound of $C/\log R$.

Applying \eqref{eq:Scutoff} to $\psi_R$ by approximation, we obtain
for $R>1$
\begin{equation*}
 0<\tfrac12\int_{B_1^S}h^{-2}
 \le\tfrac12\int_S h^{-2}\psi_R^2
 \le 2\int_S|\nabla_S\psi_R|^2\longrightarrow0,
\end{equation*}
a contradiction.
\end{proof}

\begin{proof}[Proof of Proposition~\ref{prop:sep}]
Suppose a closed connected orientable embedded surface $S_0$ does
not separate $M$. Join the
endpoints of a short arc transverse to $S_0$ by a path in its
complement. We obtain a smooth embedded loop
meeting $S_0$ transversely once. A Thom form for the loop is a smooth
closed two-form $\omega$ supported in a compact tubular neighborhood
of the loop. With a suitable orientation, $\int_{S_0}\omega=1$.

Minimize mass in the metric $(f/h)g$ over locally integral
two-currents $T$ on $M$ satisfying
\begin{equation*}
 \partial T=0,\qquad T(\omega)=1 .
\end{equation*}
The current carried by $S_0$ has finite
mass. Since $f/h$ is positive and smooth, a minimizing sequence has
uniformly bounded $g$-mass on each compact set. Local compactness
for integral currents and a diagonal subsequence give a locally
integral limit with zero boundary. Its pairing with $\omega$ is one
because $\omega$ has compact support. Lower semicontinuity of mass
on relatively compact open sets, followed by exhaustion, gives a
minimizer.

By interior regularity for area-minimizing integral hypersurfaces in
dimension two, its support is a smooth embedded surface with locally
constant multiplicity \cite[Chapters 6 and 7]{Simon}. The current orients
each component. The support is nonempty and each component is
closed in $M$, hence complete for the induced metric of $g$.
Notice that area in $(f/h)g$ on a surface is precisely area in $g$ with density
$f/h$. Compactly supported variations on any component now contradict
Lemma~\ref{lem:no}.
\end{proof}

\begin{lemma}\label{lem:connected}
If $M$ has one end, both sides of every regular level of $G$ are
connected, and the level itself is connected.
\end{lemma}

\begin{proof}
For a regular value
$a>0$, $\{G\ge a\}$ is compact by Lemma~\ref{lem:green}. The maximum
principle forces every component of $\{G>a\}$ to contain the pole.
The minimum principle excludes relatively compact components of
$\{G<a\}$. Since $M$ has one end, the complement of the compact
domain $\{G\ge a\}$ has only one unbounded component. This proves
connectedness on both sides.

If the level had two distinct components, take a short transverse
arc through each. Join their endpoints in pairs by paths on the two
connected sides. The resulting loop crosses the first component
exactly once, contradicting Proposition~\ref{prop:sep}.
\end{proof}

\section{Green function estimates and properness}\label{sec:proper}

We now relate the normal of the immersion to the intrinsic geometry
of the Green levels. We first derive an estimate for $\beta$ valid
for arbitrary cutoffs. 

\subsection{A weighted estimate for \texorpdfstring{$\beta$}{beta}}
\begin{lemma}\label{lem:tilt}
For every compactly supported Lipschitz function $\eta$ on $M$,
\begin{equation}\label{eq:tilt}
 \int_M\eta^2\left(\frac{|\mathring{A}|^2}{\sqrt\beta}+\beta^{5/2}
                +\frac{\sqrt\beta}{h^2}\right)
 \le C\int_M\left(\sqrt\beta\,|\nabla\eta|^2+
                         \beta|\eta|\,|\nabla\eta|\right).
\end{equation}
\end{lemma}

\begin{proof}
Let $X=\nabla\log h$. By \eqref{eq:gradb} and \eqref{eq:db},
\begin{equation*}
 \Div X=3\beta-|X|^2,\qquad
 \Div X-\tfrac12|X|^2=\tfrac32(\beta^2+h^{-2}).
\end{equation*}
Using \eqref{eq:dbeta} and \eqref{eq:gradbeta}, we obtain
\begin{align*}
 &2\sqrt\beta\,\Div(\nabla\sqrt\beta+\sqrt\beta\,X)\\
 &\quad=\Delta\beta-\frac{|\nabla\beta|^2}{2\beta}
        +\ip{\nabla\beta}{X}+2\beta\Div X\\
 &\quad=(1-\beta)|\mathring{A}|^2-\frac{|\nabla\beta+\beta X|^2}{2\beta}
        +\beta\left(\Div X-\tfrac12|X|^2\right)\\
 &\quad=(1-\beta)|\mathring{A}|^2-\frac{|\mathring{A} X|^2}{2\beta}
        +\tfrac32\beta(\beta^2+h^{-2}).
\end{align*}
Since $\mathring{A}$ is trace free, $|\mathring{A} X|^2\le\tfrac23|\mathring{A}|^2|X|^2$.
Using $|X|^2\le\beta(2-\beta)$, we get
\begin{equation*}
 2\Div(\nabla\sqrt\beta+\sqrt\beta\,X)
 \ge\frac{1-2\beta}{3\sqrt\beta}|\mathring{A}|^2
      +\tfrac32\sqrt\beta(\beta^2+h^{-2}).
\end{equation*}
Multiplying by $\eta^2$ and integrating by parts gives
\begin{equation}\label{eq:firstpower}
\begin{aligned}
 &\int_M\eta^2\left(\frac{1-2\beta}{3\sqrt\beta}|\mathring{A}|^2+
                \tfrac32\beta^{5/2}+\frac{3\sqrt\beta}{2h^2}\right)\\
 &\qquad\le -4\int_M\eta\ip{\nabla\eta}{\nabla\sqrt\beta+\sqrt\beta\,X}.
\end{aligned}
\end{equation}

We now take $v=\beta$ in \eqref{eq:product}. By \eqref{eq:dbeta},
\begin{align*}
 \beta(\Delta+|\mathring{A}|^2)\beta
 &=\beta|\mathring{A}|^2-3\beta^3-\ip{\nabla\beta^2}{X}\\
 &=\beta|\mathring{A}|^2-\beta^2|X|^2-\Div(\beta^2X).
\end{align*}
Thus
\begin{equation*}
 \int_M\eta^2\left(\beta|\mathring{A}|^2-\beta^2|X|^2\right)
 \le\int_M\beta^2|\nabla\eta|^2
    -2\int_M\eta\beta^2\ip{\nabla\eta}{X}.
\end{equation*}
Adding this to \eqref{eq:firstpower} and using $|X|^2\le\beta(2-\beta)$ gives
\begin{align*}
 &\int_M\eta^2\left[
 \underbrace{\left(\tfrac{1-2\beta}{3}+\beta^{3/2}\right)}_{\ge\,1/4}
     \frac{|\mathring{A}|^2}{\sqrt\beta}
 +\underbrace{\left(\tfrac32-\sqrt\beta(2-\beta)\right)}_{\ge\,3/8}
     \beta^{5/2}+\frac{3\sqrt\beta}{2h^2}\right]\\
 &\quad\le\int_M\beta^2|\nabla\eta|^2
 -2\int_M\eta\ip{\nabla\eta}{2\nabla\sqrt\beta+(2\sqrt\beta+\beta^2)X}.
\end{align*}
Since $0<\beta<2$ and $|X|\le\sqrt{2\beta}$, we have
$|\nabla\sqrt\beta|\le C(|\mathring{A}|+\beta)$ by \eqref{eq:gradbeta}.
Young's inequality then gives
\begin{align*}
 \mathrm{RHS}
 &\le C\int_M\left(\sqrt\beta\,|\nabla\eta|^2
        +\beta|\eta|\,|\nabla\eta|+|\eta|\,|\mathring{A}|\,|\nabla\eta|\right)\\
 &\le\tfrac18\int_M\eta^2\frac{|\mathring{A}|^2}{\sqrt\beta}
     +C\int_M\left(\sqrt\beta\,|\nabla\eta|^2+\beta|\eta|\,|\nabla\eta|\right).
\end{align*}
Absorbing the first term gives \eqref{eq:tilt}.
\end{proof}

\subsection{Uniform estimates between Green levels}
On $M\setminus\{p\}$ put
\begin{equation*}
 w=|\nabla\log G|,\qquad \Sigma_s=\{-\log G=s\}.
\end{equation*}
Since $G$ is harmonic away from $p$, $\Delta\log G=-w^2$.
By Lemma~\ref{lem:green}, we can choose $s_0>1$ so that $w$ is bounded
on $\{-\log G\ge s_0\}$. Each regular level is a closed orientable surface
and is connected by Lemma~\ref{lem:connected}. If $K$ denotes its Gauss
curvature, then
\begin{equation}\label{eq:gb}
 \int_{\Sigma_s} K\dd\sigma=2\pi\chi(\Sigma_s)\le4\pi .
\end{equation}

A cutoff that decreases linearly from one to zero as $-\log G$ goes
from $s$ to $s+1$ has gradient of length $w$ on this region.
The next estimate will allow us to bound the right-hand side of
\eqref{eq:tilt} uniformly in $s$.

\begin{proposition}\label{prop:slab}
There is a constant $C$ such that for all $s\ge s_0+2$,
\begin{equation}\label{eq:slab}
 \int_{\{s<-\log G<s+1\}}w\left(w^2+|\nabla\log w|^2+|\mathring{A}|^2\right)\le C.
\end{equation}
Terms containing $\log w$ are integrated over $\{w>0\}$.
\end{proposition}

\begin{proof}
On $\{w>0\}$ let $N=-\nabla\log G/w$ and let $L$ be the second
fundamental form of $\Sigma_s$ with respect to $N$. The Hessian of
$-\log G$ has tangential block $wL$, mixed part
$\nabla_{\Sigma_s}w$ and normal entry $\partial_Nw$.
Thus $\tr L=w-\partial_N\log w$. The Bochner formula and the
Gauss equation give
\begin{align*}
 \frac{\Delta w}{w}
 &=|L|^2+|\nabla_{\Sigma_s}\log w|^2+2w\partial_N\log w+\Ric(N,N),\\
 2\Ric(N,N)&=-|\mathring{A}|^2-2K+(\tr L)^2-|L|^2 .
\end{align*}
Since $|L|^2\ge(\tr L)^2/2$ and
\begin{equation*}
 \tfrac34(w-\partial_N\log w)^2+2w\partial_N\log w
 =\tfrac34\bigl(w^2+(\partial_N\log w)^2\bigr)
   -\tfrac12\ip{\nabla\log w}{\nabla\log G},
\end{equation*}
we obtain
\begin{equation}\label{eq:boch}
 \Delta w\ge w\left[\tfrac34\bigl(w^2+|\nabla\log w|^2\bigr)
 -\tfrac12\ip{\nabla\log w}{\nabla\log G}-\tfrac12|\mathring{A}|^2-K\right].
\end{equation}

Let $\chi$ be a compactly supported Lipschitz function on $\RR$ that
vanishes on $(-\infty,s_0]$. In integrals over $M$, we evaluate $\chi$
and $\chi'$ at $-\log G$, so $\nabla\chi=-\chi'\nabla\log G$.
Lemma~\ref{lem:green} ensures that these test functions have compact support
away from $p$. Set $w_\varepsilon=\sqrt{w^2+\varepsilon}$. The chain rule and
the Bochner formula give
\begin{align*}
 -2\int_M\chi\ip{\nabla\chi}{\nabla w_\varepsilon}
 &=\int_M\chi^2\Delta w_\varepsilon
 \ge\int_{\{w>0\}}\chi^2\frac{w}{w_\varepsilon}\Delta w\\
 &=\int_{\{w>0\}}\chi^2\frac{w^2}{w_\varepsilon}
 \left(|L-wg_{\Sigma_s}|^2+|\nabla_{\Sigma_s}\log w|^2+\Ric(N,N)\right).
\end{align*}
As $\varepsilon\downarrow0$, the left-hand side and the Ricci term
converge by dominated convergence. Fatou's lemma, the identity
$\tr L=w-\partial_N\log w$ and the Gauss equation then give
$\int_{\{w>0\}}\chi^2w(|\nabla\log w|^2+|K|)<\infty$.
Applying \eqref{eq:boch} in the first line and passing to the limit,
we obtain by the coarea formula and \eqref{eq:gb}
\begin{align*}
 4\pi\int_{\RR}\chi^2\dd r
 \ge \int_M\chi^2wK
 &\ge \int_M\chi^2w\left[\tfrac34(w^2+|\nabla\log w|^2)
                        -\tfrac12|\mathring{A}|^2\right]\\
 &\quad-\tfrac12\int_M\chi(\chi+4\chi')w
                   \ip{\nabla\log w}{\nabla\log G}.
\end{align*}
Since $|\nabla\sqrt{w_\varepsilon}|^2\le\tfrac14 w|\nabla\log w|^2$
on $\{w>0\}$, we can test \eqref{eq:stable} with $\chi\sqrt{w_\varepsilon}$
and let $\varepsilon\downarrow0$ to obtain
\begin{equation*}
 0\ge\int_M w\left[\chi^2|\mathring{A}|^2-
 \left|\tfrac{\chi}{2}\nabla\log w-\chi'\nabla\log G\right|^2\right].
\end{equation*}
We add the last two inequalities and multiply by four. Expanding the
square and using $|\nabla\log G|^2=w^2$ gives
\begin{align*}
 16\pi\int_{\RR}\chi^2\dd r
 &\ge 2\int_M\chi^2w\bigl(|\nabla\log w|^2+|\mathring{A}|^2\bigr)
     +\int_M\bigl(3\chi^2-4(\chi')^2\bigr)w^3\\
 &\quad-2\int_M\chi(\chi+2\chi')w
     \ip{\nabla\log w}{\nabla\log G}.
\end{align*}
To complete the square with half of the $|\nabla\log w|^2$ term, we write
\begin{align*}
 &\chi^2|\nabla\log w|^2
   -2\chi(\chi+2\chi')\ip{\nabla\log w}{\nabla\log G}\\
 &\qquad=\left|\chi\nabla\log w-(\chi+2\chi')\nabla\log G\right|^2
   -(\chi+2\chi')^2w^2.
\end{align*}
Dropping the nonnegative square, we obtain
\begin{equation}\label{eq:greenmain}
\begin{aligned}
 16\pi\int_{\RR}\chi^2\dd r
 &\ge\int_M\chi^2w\left(|\nabla\log w|^2+2|\mathring{A}|^2\right)\\
 &\quad+\int_M\bigl(2\chi^2-4\chi\chi'-8(\chi')^2\bigr)w^3.
\end{aligned}
\end{equation}

\medskip
\noindent\textit{Choice of cutoff.}
For $s\ge s_0+2$, set
\begin{equation*}
 \psi_s(r)=
 \begin{cases}
 e^{(r-s)/4},& r\le s,\\
 e^{-3(r-s)/4},& r>s.
 \end{cases}
\end{equation*}
On both intervals,
\begin{equation*}
 2\psi_s^2-4\psi_s\psi_s'-8(\psi_s')^2=\tfrac12\psi_s^2.
\end{equation*}
Take $\chi=\rho\psi_s$, where $\rho$ equals one on $[s_0+1,3s]$,
vanishes outside $[s_0,3s+1]$ and is linear on the two remaining
intervals. Then $\int_{\RR}\chi^2\dd r\le\int_{\RR}\psi_s^2\dd r=8/3$.

It remains to bound the $w^3$ term in \eqref{eq:greenmain} on the two
transition intervals. Since $|\nabla G|=e^{-r}w$ on $\Sigma_r$,
\eqref{eq:flux} gives $\int_{\Sigma_r}w\dd\sigma=e^r$ for every regular
value $r$. By the coarea formula and the bound on $w$, for $a\ge s_0$,
\begin{equation*}
 \int_{\{a<-\log G<a+1\}}w^3
 =\int_a^{a+1}\int_{\Sigma_r}w^2\dd\sigma\dd r
 \le C\int_a^{a+1}e^r\dd r\le Ce^a.
\end{equation*}
On $[s_0,s_0+1]$, both $\chi$ and $\chi'$ are uniformly bounded.
On $[3s,3s+1]$, $|\chi|+|\chi'|\le Ce^{-3s/2}$, so
\begin{equation*}
 \int_{\{3s<-\log G<3s+1\}}\bigl|2\chi^2-4\chi\chi'-8(\chi')^2\bigr|w^3
 \le Ce^{-3s}e^{3s}=C.
\end{equation*}
Since $\chi=\psi_s\ge e^{-3/4}$ on $[s,s+1]$, \eqref{eq:greenmain}
now gives \eqref{eq:slab}.
\end{proof}

\subsection{Properness and an exhaustion of finite cubic energy}
\begin{proposition}\label{prop:proper}
The immersion is proper and $\beta\to0$ at infinity for each fixed
$o\in\HH^4$. Moreover, for a constant $C$ independent of $o$,
\begin{equation}\label{eq:total}
 \int_M\left(\frac{|\mathring{A}|^2}{\sqrt\beta}+\beta^{5/2}
                +\frac{\sqrt\beta}{h^2}\right)\le C,
 \qquad \int_M h^{-3}\le C .
\end{equation}
There is a smooth, nonnegative proper function $u$ on $M$ such that
\begin{equation}\label{eq:cubic}
 \int_M|\nabla u|^3<\infty
 \quad\text{and}\quad u\to \infty \text{ 
 at the end}.
\end{equation}
\end{proposition}

\begin{proof}
Choose $\chi$ equal to one on $[s,s+1]$, supported in $(s-1,s+2)$,
with $0\le\chi\le1$ and bounded derivative, where $s\ge s_0+3$.
Test $\Delta\log h\ge\beta$ against $\chi(-\log G)^2w$. Since
$|\nabla\log h|^2\le2\beta$, integration by parts gives
\begin{align*}
 \int_M\chi^2 w\beta
 &\le \int_M\ip{\nabla\log h}{2\chi\chi'w\nabla\log G-\chi^2\nabla w}\\
 &\le \sqrt{2}\int_M\chi\sqrt{w\beta}\,
       \bigl(2|\chi'|w^{3/2}+\chi\sqrt{w}\,|\nabla\log w|\bigr)\\
 &\le \tfrac12\int_M\chi^2 w\beta
       +C\int_M\left((\chi')^2w^3+\chi^2w|\nabla\log w|^2\right).
\end{align*}
The last integral is bounded uniformly by Proposition~\ref{prop:slab}.
Writing $D_s=\{s<-\log G<s+1\}$, we obtain
\begin{equation*}
 \int_{D_s}\beta w\le C,\qquad
 \int_{D_s}\sqrt\beta\,w^2\le
 \left(\int_{D_s}\beta w\right)^{1/2}
 \left(\int_{D_s}w^3\right)^{1/2}\le C.
\end{equation*}
The second estimate is the Cauchy--Schwarz inequality.

Now let $\eta$ equal one for $-\log G\le s$, decrease linearly to zero
on $D_s$, and vanish for $-\log G\ge s+1$. It extends as one near the
pole and has compact support. Since $|\nabla\eta|=w$ on $D_s$,
Lemma~\ref{lem:tilt} gives
\begin{equation*}
 \int_{\{-\log G\le s\}}\left(\frac{|\mathring{A}|^2}{\sqrt\beta}+\beta^{5/2}
                     +\frac{\sqrt\beta}{h^2}\right)
 \le C\int_{D_s}\left(\sqrt\beta\,w^2+\beta w\right)\le C .
\end{equation*}
The bound is independent of $o$ since the cutoffs depend only on $G$,
the constant in Lemma~\ref{lem:tilt} is universal, and the estimate
in Proposition~\ref{prop:slab} does not involve $o$.
Letting $s\to\infty$ and using $h^{-2}\le2\beta$ gives \eqref{eq:total}.

By \eqref{eq:gradbeta} and \eqref{eq:curv}, $|\nabla\beta|$ is
bounded. If $\beta$ did not tend to zero, we could find infinitely
many disjoint balls of a fixed radius on which $\beta$ is bounded
below by a positive constant. This contradicts \eqref{eq:vol}
and \eqref{eq:total}. Since $h^{-2}\le2\beta$, we have $h\to\infty$,
which proves properness.

Finally, choose a smooth nonnegative function $u$ of $-\log G$ that
is constant near the pole and equals $\log(-\log G)$ outside a compact
set. It is proper by Lemma~\ref{lem:green}. For a sufficiently large
integer $j_0$,
\begin{equation*}
 \int_{\{-\log G>j_0\}}|\nabla u|^3
 \le\sum_{j=j_0}^\infty j^{-3}\int_{D_j}w^3
 \le C\sum_{j=j_0}^\infty j^{-3}<\infty ,
\end{equation*}
as claimed.
\end{proof}

\section{The ideal boundary of the end}\label{sec:ideal}

Write $r=d_{\HH^4}(o,F)$ and recall that $h=\cosh r$.
Let $Y$ be the angular projection from $o$ to the unit sphere
$\Sphere^3\subset T_o\HH^4$.
By \eqref{eq:gradb} and Proposition~\ref{prop:proper},
\begin{equation*}
 |\nabla r|=\frac{|\nabla\log h|}{\tanh r}\longrightarrow0
 \qquad\text{at infinity}.
\end{equation*}
Take $a$ sufficiently large that $|\nabla r|^2\le\tfrac12$ and
$h^2\ge2$ on $E=\{-\log G>a\}$. In polar coordinates the hyperbolic
metric is $dr^2+\sinh^2r\,g_{\Sphere^3}$. Pulling it back by
$F=(r,Y)$ gives
\begin{equation*}
 g=dr\otimes dr+\sinh^2r\,\widetilde g,\qquad
 \widetilde g:=Y^*g_{\Sphere^3}=\frac{g-dr\otimes dr}{\sinh^2r}.
\end{equation*}
For every tangent vector $V$ on $E$, the Cauchy--Schwarz inequality gives
\begin{equation*}
 \tfrac12|V|_g^2
 \le (1-|\nabla r|^2)|V|_g^2
 \le |V|_g^2-\ip{\nabla r}{V}^2
 =\sinh^2r\,\widetilde g(V,V)
 \le |V|_g^2.
\end{equation*}
Since $h^2/2\le\sinh^2r=h^2-1\le h^2$, we obtain
\begin{equation*}
 \frac{1}{2h^2}g\le\frac{1}{2\sinh^2r}g
 \le \widetilde g\le\frac{1}{\sinh^2r}g\le\frac{2}{h^2}g.
\end{equation*}
In particular, $\widetilde g(V,V)=|dY(V)|^2>0$ for $V\ne0$. Thus $dY$ is
invertible and $Y\colon(E,\widetilde g)\to\Sphere^3$ is a local isometry.
Since $\dim M=3$ and $\widetilde g^{-1}\le Ch^2g^{-1}$, we have
\begin{align*}
 \dd V_{\widetilde g}&=\sqrt{\frac{\det \widetilde g}{\det g}}\dd V_g\le Ch^{-3}\dd V_g,\\
 |du|_{\widetilde g}^2&=\widetilde g^{-1}(du,du)\le Ch^2g^{-1}(du,du)=Ch^2|\nabla u|^2.
\end{align*}
Integrating over $E$, we obtain
\begin{equation}\label{eq:angenergy}
 \Vol_{\widetilde g}(E)+\int_E|du|_{\widetilde g}^3\dd V_{\widetilde g}
 \le C\int_E\bigl(h^{-3}+|\nabla u|^3\bigr)\dd V_g<\infty
\end{equation}
by \eqref{eq:total} and \eqref{eq:cubic}. The exponent three is
important here. The cubic energy is conformally invariant in
dimension three, and its restriction to almost every two-dimensional
slice controls oscillation.

\begin{proposition}\label{prop:ideal}
There is a point $\theta\in\Sphere^3$ such that $Y\to\theta$
along every divergent sequence in $M$. In particular,
\begin{equation*}
 \partial_\infty F(M)=\{\theta\}.
\end{equation*}
\end{proposition}

\begin{proof}
Suppose $\theta$ and $\theta'$ are distinct cluster points of $Y$
at infinity. Choose a large regular value $a$ of $-\log G$ such that
$\theta\notin Y(\partial E)$ for $E=\{-\log G>a\}$. This is possible
because $Y^{-1}(\theta)$ is discrete, hence countable, in the
region where $Y$ is a local diffeomorphism. Fix
\begin{equation*}
 0<\delta_0<\min\{d(\theta,Y(\partial E)),d(\theta,\theta'),\pi/2\},
\end{equation*}
with distances measured in the round metric. Set $\rho(p)=d(Y(p),\theta)$
for $p\in E$. For $0<\delta<\delta_0$, put
\begin{equation*}
 S_\delta=\partial B_{\Sphere^3}(\theta,\delta),\qquad
 P_\delta=E\cap Y^{-1}(S_\delta)=\{\rho=\delta\}.
\end{equation*}
Since $S_\delta$ avoids $Y(\partial E)$, each $P_\delta$ is a smooth
surface closed in $M$. As $Y\colon(E,\widetilde g)\to\Sphere^3$ is a
local isometry, for $0<\rho(p)<\delta_0$ we have
\begin{equation*}
 |\nabla^{\widetilde g}\rho(p)|_{\widetilde g}
 =\bigl|dY_p(\nabla^{\widetilde g}\rho(p))\bigr|_{g_{\Sphere^3}}
 =\bigl|\nabla^{\Sphere^3}d(\cdot,\theta)\bigr|_{g_{\Sphere^3}}(Y(p))=1.
\end{equation*}
Applying the coarea formula to $\rho$ and using \eqref{eq:angenergy},
we obtain for almost every $\delta\in(0,\delta_0)$
\begin{equation}\label{eq:slice}
 \operatorname{Area}_{\widetilde g}(P_\delta)+
     \int_{P_\delta}|d(u|_{P_\delta})|_{\widetilde g}^3\dd A_{\widetilde g}<\infty .
\end{equation}

\medskip
\noindent\textit{Claim.} Every $P_\delta$ satisfying \eqref{eq:slice}
is compact.\par\nobreak
\smallskip\nobreak
Fix such a $\delta$ and suppose that $P_\delta$ is noncompact.
Since $P_\delta$ is closed in $M$, the restriction of $u$ to $P_\delta$
is proper. Choose $p_j\in P_\delta$ with $t_j=u(p_j)$ and
$t_{j+1}>t_j+2$. Then the sets
\begin{equation*}
 U_j=\{p\in P_\delta:|u(p)-t_j|<1\}
\end{equation*}
have compact closures and are pairwise disjoint. Thus \eqref{eq:slice} gives
\begin{equation*}
 \int_{U_j}\bigl(1+|\nabla_{P_\delta}u|^3\bigr)\dd A_{\widetilde g}
 \longrightarrow 0,
 \qquad |\nabla_{P_\delta}u|=|d(u|_{P_\delta})|_{\widetilde g}.
\end{equation*}

The map $Y|_{P_\delta}\colon P_\delta\to S_\delta$ is a local isometry,
and $S_\delta$ is a round sphere of radius $R=\sin\delta$. For each
direction $\alpha\in[0,2\pi)$ at $p_j$, follow the unit speed geodesic
$\gamma_\alpha$ in $P_\delta$ until it first meets $\partial U_j$ or
reaches length $R$, whichever comes first. Denote this time by
$b(\alpha)$. Compactness of $\overline{U_j}$ ensures that the geodesic
exists up to this time. The images under $Y$ are radial geodesics from
$Y(p_j)$ with distinct initial directions. Since the injectivity
radius of $S_\delta$ is $\pi R>R$, the map
$(s,\alpha)\mapsto\gamma_\alpha(s)$ is injective for $0<s<b(\alpha)$.
In these coordinates,
\begin{equation*}
 \dd A_{\widetilde g}=R\sin(s/R)\dd s\dd\alpha
 \ge \tfrac{2}{\pi}s\dd s\dd\alpha.
\end{equation*}
Fix $\alpha$ and write $b=b(\alpha)$. If $b=R$, then
$\int_0^b s\dd s=R^2/2$. If $b<R$, then by the H\"older inequality,
\begin{align*}
 1&=|u(\gamma_\alpha(b))-u(p_j)|
 \le \int_0^b|\nabla_{P_\delta}u|\dd s\\
 &\le \left(\int_0^b|\nabla_{P_\delta}u|^3s\dd s\right)^{1/3}
      \left(\int_0^b s^{-1/2}\dd s\right)^{2/3}.
\end{align*}
Hence in the latter case
$\int_0^b|\nabla_{P_\delta}u|^3s\dd s\ge 1/(4b)\ge 1/(4R)$.
Combining the two cases and integrating over all directions, we obtain
\begin{align*}
 \int_{U_j}\bigl(1+|\nabla_{P_\delta}u|^3\bigr)\dd A_{\widetilde g}
 &\ge \frac{2}{\pi}\int_0^{2\pi}\int_0^{b(\alpha)}
 \bigl(1+|\nabla_{P_\delta}u|^3\bigr)s\dd s\dd\alpha\\
 &\ge 4\min\left\{\frac{R^2}{2},\frac{1}{4R}\right\}>0.
\end{align*}
This contradicts the convergence to zero and proves the claim.

\medskip
Take a regular value $s>a$ of $-\log G$ so large that the tail
$\{-\log G>s\}$ misses $P_\delta$.
It is connected by Lemma~\ref{lem:connected}. Its image under $Y$
must therefore lie on one side of $S_\delta$. But the sequences
converging to $\theta$ and $\theta'$ eventually belong to this tail
and have images on opposite sides. This contradiction proves
uniqueness of the cluster point. Compactness of $\Sphere^3$ and
properness of $F$ finish the proof.
\end{proof}

\section{The graphical end and rigidity}\label{sec:graph}

\subsection{A single sheet}
\begin{lemma}\label{lem:graph}
After a hyperbolic isometry, the restriction of $F$ to the complement
of a compact set is a graph over $\{|\xi|>R_0\}\subset\RR^3$ in the
upper half-space model. Its height $z=z(\xi)>0$ satisfies
\begin{equation}\label{eq:asymptotic}
 z=o(|\xi|),\qquad |Dz|\longrightarrow0 .
\end{equation}
Its Euclidean unit normal tends to $-e_z$, where
$e_z:=\partial_z$ denotes the upward Euclidean unit vector. Here and below, $D$
is the Euclidean gradient in the indicated coordinates, and
$\dd\xi$ is the Euclidean volume element on $\RR^3$.
\end{lemma}

\begin{proof}
Choose upper half-space coordinates $F=(\xi,z)$ so that the ideal
point in Proposition~\ref{prop:ideal} is $\infty$. Since $F$ is proper,
$|\xi|^2+z^2\to\infty$ along every divergent sequence in $M$.
Write $\nu=zN$, where $N$ is the Euclidean unit normal.

\medskip
\noindent\textit{Claim.} The Euclidean unit normal $N$ converges to $-e_z$
at infinity.\par\nobreak
\smallskip\nobreak
Set $f=|N+e_z|^2$. For $T>0$, take $o_T=(0,T)$ in
Proposition~\ref{prop:proper}. Then
\begin{equation*}
 h_T=\cosh d_{\HH^4}(o_T,F)=\frac{|\xi|^2+z^2+T^2}{2Tz},
 \qquad \beta_T=1-\ip{N}{zD\log h_T}.
\end{equation*}
At each fixed point of $M$, as $T\to\infty$,
\begin{align*}
 zD\log h_T&=\frac{2z(\xi,z)}{|\xi|^2+z^2+T^2}-e_z\longrightarrow-e_z,\\
 \beta_T&\longrightarrow 1+\ip{N}{e_z}=\tfrac12 f.
\end{align*}
Since \eqref{eq:total} is uniform in $T$, Fatou's lemma gives
\begin{equation*}
 \int_M f^{5/2}=\int_M|N+e_z|^5
 \le 2^{5/2}\liminf_{T\to\infty}\int_M\beta_T^{5/2}\le C.
\end{equation*}
Since $0<\beta_T<2$ and $|\nabla\log h_T|<1$, it follows from
\eqref{eq:gradbeta} and \eqref{eq:curv} that
\begin{equation*}
 |\nabla\beta_T|=|(\mathring{A}+\beta_T I)\nabla\log h_T|
 \le (|\mathring{A}|+2)|\nabla\log h_T|\le C_0
\end{equation*}
for some $C_0>0$ independent of $T$. Given $p,q\in M$, let $\gamma$
be a unit-speed minimizing geodesic from $p$ to $q$. Then
\begin{equation*}
 |\beta_T(p)-\beta_T(q)|
 \le\int_0^{d_M(p,q)}|\ip{\nabla\beta_T}{\gamma'}|\dd s
 \le C_0d_M(p,q).
\end{equation*}
Letting $T\to\infty$ with $p$ and $q$ fixed gives
\begin{equation*}
 |f(p)-f(q)|\le 2C_0d_M(p,q).
\end{equation*}

Suppose that $f(p_i)\ge\varepsilon>0$ along a divergent sequence
$p_i\in M$. Fix $r=\varepsilon/(4C_0)$. For every $q\in B_r(p_i)$,
\begin{equation*}
 f(q)\ge f(p_i)-2C_0d_M(p_i,q)
 \ge\varepsilon-2C_0r=\frac{\varepsilon}{2}.
\end{equation*}
Fix $p_0\in M$. Since $d_M(p_0,p_i)\to\infty$, we may pass to a
subsequence such that $d_M(p_0,p_{i+1})>d_M(p_0,p_i)+2r$.
For $j>i$, the triangle inequality gives
\begin{equation*}
 d_M(p_i,p_j)\ge d_M(p_0,p_j)-d_M(p_0,p_i)>2r.
\end{equation*}
Thus the intrinsic balls $B_r(p_i)$ are pairwise disjoint.
For each $m\ge1$, \eqref{eq:vol} gives
\begin{align*}
 \int_M f^{5/2}
 &\ge\sum_{i=1}^m\int_{B_r(p_i)} f^{5/2}\\
 &\ge\left(\frac{\varepsilon}{2}\right)^{5/2}
       \sum_{i=1}^m\Vol B_r(p_i)
 \ge cmr^3\left(\frac{\varepsilon}{2}\right)^{5/2}.
\end{align*}
Letting $m\to\infty$ contradicts the finiteness of $\int_M f^{5/2}$.
Hence $f\to0$ at infinity, which proves the claim.

\medskip
Now fix $T=1$. Since $|zD\log h_1|^2=1-h_1^{-2}$, we have
\begin{equation*}
 |zD\log h_1-N|^2=2\beta_1-h_1^{-2}\longrightarrow0
\end{equation*}
by Proposition~\ref{prop:proper}. Since $N\to-e_z$ by the claim, we obtain
\begin{equation*}
 zD\log h_1=\frac{2z(\xi,z)}{|\xi|^2+z^2+1}-e_z\longrightarrow-e_z.
\end{equation*}
Taking the inner product with $e_z$ gives
\begin{equation*}
 \frac{2z^2}{|\xi|^2+z^2+1}
 =1+\ip{zD\log h_1}{e_z}\longrightarrow 0.
\end{equation*}
As $|\xi|^2+z^2\to\infty$, it follows that $|\xi|\to\infty$ and
$z=o(|\xi|)$.

Thus the horizontal projection $\xi$ is proper. Since $N\to-e_z$,
it is also a local diffeomorphism outside a compact set. Hence for
sufficiently large $R_0$ the map
\begin{equation}\label{eq:cover}
 \xi\colon\{p\in M:|\xi(p)|>R_0\}
 \longrightarrow \RR^3\setminus\overline{B}_{R_0}(0)
\end{equation}
is a proper local diffeomorphism and therefore a covering.
The exterior of a ball in $\RR^3$ is simply connected, so each
component of the domain of \eqref{eq:cover} maps diffeomorphically
onto it. Each such component is unbounded. Since the complement
of the domain is compact and $M$ has one end, there is only one
component. On this graph,
\begin{equation*}
 \frac{1}{\sqrt{1+|Dz|^2}}=-\ip{N}{e_z}\longrightarrow1,
\end{equation*}
which gives the gradient limit in \eqref{eq:asymptotic}.
\end{proof}

\subsection{Height bounds}
\begin{lemma}\label{lem:height}
There are constants $0<c<C<\infty$ such that
\begin{equation}\label{eq:height}
 c\le z(\xi)\le C
\end{equation}
on the exterior graph, after increasing $R_0$ (see Lemma \ref{lem:graph}) if necessary.

\end{lemma}

\begin{proof}
Set $W=(1+|Dz|^2)^{1/2}$ and let
$\mathcal L v=\Div(W^{-1}Dv)$ on the Euclidean space. For the
downward normal $(Dz,-1)/W$, the averaged mean curvature equation
is
\begin{equation*}
 1=\frac{z}{3}\mathcal L z+\frac1W.
\end{equation*}
Hence for $\gamma>0$,
\begin{align*}
 \mathcal L(z^{-\gamma})
 &=-\gamma z^{-\gamma-1}\mathcal L z
      +\gamma(1+\gamma)z^{-\gamma-2}\frac{|Dz|^2}{W}\\
 &=\gamma z^{-\gamma-2}\frac{|Dz|^2}{W}
       \left(1+\gamma-\frac{3}{W+1}\right).
\end{align*}
As $W\to1$ and $W\ge1$, the factor in parentheses is nonnegative
for $\gamma=1/2$ and negative sufficiently far out for $\gamma=1/4$.
Thus on $|\xi|>R_0$ the operator is uniformly elliptic, and
\begin{equation*}
 V=z^{-1/2},\qquad \mathcal L V\ge0,\qquad
 \mathcal L\sqrt V\le0 .
\end{equation*}

We claim that for all $R>2R_0$,
\begin{equation}\label{eq:harnack}
 \sup_{|\xi|=R} V\le C\inf_{|\xi|=R} V.
\end{equation}
On a ball $B_{4r}\subset\{R/2<|\xi|<2R\}$, local boundedness
for $V$ and the weak Harnack inequality for $\sqrt V$ give
\begin{equation*}
 \sup_{B_r}V
 \le \frac{C}{|B_{2r}|}\int_{B_{2r}} V
 = \frac{C}{|B_{2r}|}\int_{B_{2r}}(\sqrt V)^2
 \le C\left(\inf_{B_r}\sqrt V\right)^2.
\end{equation*}
The exponent two lies below the critical exponent three in the weak
Harnack inequality \cite[Theorems 8.17 and 8.18]{GT}. A chain of a
bounded number of balls of radius comparable to $R$ proves
\eqref{eq:harnack}.

For $R>2R_0$, let $v$ be either of the functions
\begin{equation*}
 v=1-\frac{\sqrt V}{\min_{|\xi|=R}\sqrt V}
 \qquad\text{and}\qquad
 v=V-\max_{|\xi|=R}V.
\end{equation*}
Both satisfy $\mathcal L v\ge0$ in the annulus $R_0<|\xi|<R$
and $v\le0$ on $|\xi|=R$. Set $u=\max\{v,0\}$ and fix a smooth
cutoff $\eta$ that vanishes near $\overline B_{R_0}$ and equals one
outside $B_{2R_0}$. Since $\eta^2u$ vanishes on both boundary spheres
and $Du=\mathbf{1}_{\{v>0\}}Dv$ almost everywhere, integration by
parts gives
\begin{align*}
 0\le\int\eta^2u\,\mathcal L v
 &=-\int\frac{\eta^2|Du|^2}{W}
   -2\int\frac{\eta u}{W}\ip{D\eta}{Du}\\
 &=-\int\frac{|D(\eta u)|^2}{W}+\int\frac{u^2|D\eta|^2}{W}.
\end{align*}
Applying the Euclidean Sobolev inequality to the zero extension of
$\eta u$, we obtain
\begin{equation}\label{eq:height-cutoff}
 \left(\int_{2R_0<|\xi|<R}u^6\dd\xi\right)^{1/3}
 \le C\int\frac{|D(\eta u)|^2}{W}\dd\xi
 \le C\int\frac{u^2|D\eta|^2}{W}\dd\xi\le C.
\end{equation}
The last bound is independent of $R$ since $u\le1+V$ and $D\eta$
is supported in a fixed compact annulus.

If $\max_{|\xi|=R}V\to\infty$ along a sequence $R\to\infty$, then
$\min_{|\xi|=R}\sqrt V\to\infty$ by \eqref{eq:harnack}.
For the first choice of $v$, we have $u\to1$ pointwise.
Fatou's lemma and \eqref{eq:height-cutoff} would give
$\int_{|\xi|>2R_0}1\dd\xi<\infty$, a contradiction.

If $\min_{|\xi|=R}V\to0$ along a sequence $R\to\infty$, then
$\max_{|\xi|=R}V\to0$ by \eqref{eq:harnack}.
For the second choice of $v$, we have $u\to V$ pointwise.
Fatou's lemma and \eqref{eq:height-cutoff} now give
\begin{equation*}
 \int_{|\xi|>2R_0}z^{-3}\dd\xi
 =\int_{|\xi|>2R_0}V^6\dd\xi<\infty.
\end{equation*}
But $z=o(|\xi|)$ by \eqref{eq:asymptotic}, so for all sufficiently
large $R$,
\begin{equation*}
 \int_{|\xi|>R}z^{-3}\dd\xi
 \ge\int_{|\xi|>R}|\xi|^{-3}\dd\xi
 =4\pi\int_R^\infty\frac{\dd r}{r}=\infty.
\end{equation*}
Thus $V=z^{-1/2}$ is bounded above and bounded away from zero,
which proves \eqref{eq:height}.
\end{proof}

\subsection{The final stability test}
\begin{proof}[Proof of Theorem~\ref{thm:main}]
Use the half-space coordinates of Lemma~\ref{lem:graph}. The height
$z$ is defined on the whole immersion, even where it is not a graph.
Since
\begin{equation*}
 |\bn(z^{-1})|=z^{-1},\qquad \bn^2(z^{-1})=z^{-1}\bar g,
\end{equation*}
we have $z^{-1}-\nu(z^{-1})\ge0$ on $M$. Taking $h=z^{-1}$ in
\eqref{eq:jacobistatic} gives
\begin{equation}\label{eq:height-jacobi}
 (\Delta+|\mathring{A}|^2)\bigl(z^{-1}-\nu(z^{-1})\bigr)=\frac{|\mathring{A}|^2}{z}.
\end{equation}
Applying \eqref{eq:product} with $v=z^{-1}-\nu(z^{-1})$, we obtain
\begin{equation}\label{eq:last}
 \int_M \eta^2\frac{|\mathring{A}|^2}{z}\bigl(z^{-1}-\nu(z^{-1})\bigr)
 \le\int_M \bigl(z^{-1}-\nu(z^{-1})\bigr)^2|\nabla\eta|^2.
\end{equation}

On the graphical end, $\nu=z(Dz,-1)/W$, so
\begin{equation*}
 z^{-1}-\nu(z^{-1})=\frac{1}{z}-\frac{1}{zW}
 =\frac{W-1}{zW},\qquad \dd V_g=\frac{W}{z^3}\dd\xi.
\end{equation*}
Since $(W-1)^2\le W^2-1=|Dz|^2$, \eqref{eq:height} gives
\begin{equation}\label{eq:height-volume}
 \bigl(z^{-1}-\nu(z^{-1})\bigr)^2\dd V_g
 =\frac{(W-1)^2}{z^5 W}\dd\xi
 \le C|Dz|^2\dd\xi .
\end{equation}
For a smooth cutoff $\zeta$ compactly supported on the Euclidean
exterior domain, multiply $\mathcal L z\ge0$ by $\zeta^2z$.
Integration by parts and Young's inequality give
\begin{align*}
 \int\zeta^2\frac{|Dz|^2}{W}\dd\xi
 &\le -2\int\frac{\zeta z}{W}\ip{D\zeta}{Dz}\dd\xi\\
 &\le \frac12\int\zeta^2\frac{|Dz|^2}{W}\dd\xi
      +2\int\frac{z^2}{W}|D\zeta|^2\dd\xi .
\end{align*}
By \eqref{eq:height}, $z^2/W\le z^2\le C$. Choose $\zeta=1$ on
$R<|\xi|<2R$, supported in $R/2<|\xi|<4R$, with $|D\zeta|\le C/R$.
Since $|Dz|\to0$ by \eqref{eq:asymptotic}, we have
$1\le W=\sqrt{1+|Dz|^2}\le2$ on this support for all large $R$.
Absorbing the first term on the right, we obtain
\begin{align*}
 \int_{\{R<|\xi|<2R\}}|Dz|^2\dd\xi
 &\le 2\int\zeta^2\frac{|Dz|^2}{W}\dd\xi
 \le C\int|D\zeta|^2\dd\xi\\
 &\le\frac{C}{R^2}\int_{\{R/2<|\xi|<4R\}}\dd\xi\\
 &=\frac{C}{R^2}\frac{4\pi}{3}\bigl((4R)^3-(R/2)^3\bigr)
 \le CR .
\end{align*}
Choose $\eta$ on $M$ equal to one on the compact part and on the
graph up to radius $R$, vanishing beyond $2R$, with $|D\eta|\le2/R$
on the annulus. Since $|\nabla\eta|_g\le z|D\eta|$,
\eqref{eq:last} and \eqref{eq:height-volume} give
\begin{equation*}
 0\le\int_M \eta^2\frac{|\mathring{A}|^2}{z}\bigl(z^{-1}-\nu(z^{-1})\bigr)
 \le\frac{C}{R^2}\int_{\{R<|\xi|<2R\}}|Dz|^2\dd\xi
 \le\frac CR .
\end{equation*}
Letting $R\to\infty$, we obtain $|\mathring{A}|^2\bigl(z^{-1}-\nu(z^{-1})\bigr)=0$
on $M$. If $|\mathring{A}|>0$ at some point, then $z^{-1}-\nu(z^{-1})$ vanishes
in a neighborhood of that point, contradicting \eqref{eq:height-jacobi}.
Hence $\mathring{A}\equiv0$. Since $M$ is complete and $H=1$, it follows that
$F(M)$ is a horosphere.
\end{proof}

\section{One-ended counterexamples in higher dimensions}\label{sec:higher}

\begin{proof}[Proof of Theorem~\ref{thm:higher}]
Fix $n\ge4$. In the upper half-space model write
\begin{equation*}
 \HH^{n+1}=\{(x,y,z):x\in\RR,\ y\in\RR^{n-1},\ z>0\},
 \qquad \bar g=\frac{\mathrm{d}x^2+|\mathrm{d}y|^2+\mathrm{d}z^2}{z^2}.
\end{equation*}
We seek a graph $x=u(y,z)$ over the entire vertical hyperplane
$\{x=0\}$. We first explain why it suffices to solve $H=1$ with
$u(0,z)=0$ for all $z>0$.

The graph is properly embedded and diffeomorphic to
$\RR^{n-1}\times(0,\infty)\cong\RR^n$, so it has one end.
It is complete since its induced metric satisfies
\begin{equation*}
 g=\frac{|\mathrm{d}y|^2+\mathrm{d}z^2+\mathrm{d}u^2}{z^2}
 \ge\frac{|\mathrm{d}y|^2+\mathrm{d}z^2}{z^2}=g_{\HH^n}.
\end{equation*}
Since $u(0,z)=0$, the graph contains the vertical geodesic $(0,0,z)$.
If $T$ is its unit tangent, then $\ip{AT}{T}=-\ip{\nu}{\bn_T T}=0$.
Thus the graph cannot be a horosphere.

Write $D$ and $\Div_E$ for the Euclidean gradient and divergence in
$(y,z)$, and put $W=\sqrt{1+|Du|^2}$. With the unit normal
$\nu=z(1,-Du)/W$, the Killing field $\partial_x$ generating horizontal
translations has positive normal component
\begin{equation*}
 \psi=\bar g(\partial_x,\nu)=\frac{1}{zW}>0 .
\end{equation*}
For $H=1$ the Jacobi equation is $(\Delta+|\mathring{A}|^2)\psi=0$, since
translations preserve the mean curvature. Multiplying by $\varphi^2/\psi$ and
integrating by parts gives
\begin{equation*}
 \int_M\bigl(|\nabla\varphi|^2-|\mathring{A}|^2\varphi^2\bigr)
 =\int_M\psi^2\left|\nabla\left(\frac{\varphi}{\psi}\right)\right|^2
 \ge0
 \qquad (\varphi\in C_c^\infty(M)).
\end{equation*}
Thus the graph is strongly stable.

\medskip
\noindent\textit{The graph equation.}
As in Section~\ref{sec:pre}, $H=zH_E-\nu_E(z)$ with $\nu_E=\nu/z$.
Since $nH_E=-\Div_E(Du/W)$, the equation $H=1$ becomes
\begin{equation}\label{eq:horizontal}
 -z\Div_E\left(\frac{Du}{W}\right)+n\frac{u_z}{W}=n.
\end{equation}
We impose invariance under rotations of $y$ and dilations
$(x,y,z)\mapsto(\lambda x,\lambda y,\lambda z)$. Thus
\begin{equation*}
 u(y,z)=z f(r),\qquad r=\frac{|y|}{z},\qquad f(0)=f'(0)=0.
\end{equation*}
Writing $\rho=|y|$, we have
\begin{equation*}
 u_\rho=f',\qquad u_z=f-rf',\qquad
 W^2=1+(f')^2+(f-rf')^2.
\end{equation*}
Since $z\partial_\rho r=1$ and $z\partial_z r=-r$, the radial
divergence formula in $\RR^{n-1}$ gives
\begin{align*}
 z\Div_E\left(\frac{Du}{W}\right)
 &=\left(\frac{f'}{W}\right)'
   -r\left(\frac{f-rf'}{W}\right)'
   +\frac{n-2}{r}\frac{f'}{W}\\
 &=\frac{1+r^2+f^2}{W^3}f''+\frac{n-2}{r}\frac{f'}{W},
\end{align*}
where we used $WW'=(f'-r(f-rf'))f''$.
Substituting into \eqref{eq:horizontal}, we obtain
\begin{equation}\label{eq:profile}
 f''=\frac{W^2}{1+r^2+f^2}
       \left[n(f-rf'-W)-\frac{n-2}{r}f'\right].
\end{equation}

\medskip
\noindent\textit{Existence near the axis.}
To handle $f'/r$ at the origin, set
\begin{equation*}
 q(r)=\frac{f'(r)}{r},\qquad f(r)=\int_0^r s q(s)\dd s.
\end{equation*}
Adding $(n-2)q$ to both sides of \eqref{eq:profile} gives
\begin{align*}
 r q'+(n-1)q
 &=\frac{W^2}{1+r^2+f^2}\bigl[n(f-r^2q-W)-(n-2)q\bigr]+(n-2)q\\
 &=:\mathcal F(r,f,q),
 \qquad W^2=1+r^2q^2+(f-r^2q)^2 .
\end{align*}
Here $\mathcal F$ is smooth and $\mathcal F(0,0,q)=-n$. Integrating
$(r^{n-1}q)'=r^{n-2}\mathcal F$ gives
\begin{equation*}
 q(r)=r^{1-n}\int_0^r s^{n-2}\mathcal F(s,f(s),q(s))\dd s
     =\int_0^1 s^{n-2}\mathcal F(rs,f(rs),q(rs))\dd s .
\end{equation*}
For small $a>0$ this defines a contraction on the closed unit ball
in $C([0,a])$ centered at the constant $-n/(n-1)$. Indeed,
$\|f\|_\infty\le a^2\|q\|_\infty/2$, so the right-hand side converges
uniformly to $-n/(n-1)$ on this ball as $a\downarrow0$. Its Lipschitz
constant is bounded by
\begin{equation*}
 \frac{1}{n-1}\left(\frac{a^2}{2}\sup|\partial_f\mathcal F|
                         +\sup|\partial_q\mathcal F|\right)
 \longrightarrow0,
\end{equation*}
since $\partial_q\mathcal F(0,0,q)=0$.

The fixed point solves \eqref{eq:profile} for $r>0$ by differentiation.
In particular,
\begin{equation*}
 \lim_{r\downarrow0}f''(r)=-n-(n-2)q(0)=q(0)=-\frac{n}{n-1}.
\end{equation*}
Thus $f''$ and $f'/r$ have the same limit, so $u$ is $C^2$ across
$y=0$ and solves \eqref{eq:horizontal} there by continuity.
Interior elliptic regularity gives smoothness.

\medskip
\noindent\textit{Extension to all radii.}
Since $f''(0)<0$, we have $f'<0$ near zero. At a first positive
zero of $f'$, equation \eqref{eq:profile} would give
\begin{equation*}
 f''=\frac{n(1+f^2)}{1+r^2+f^2}\bigl(f-\sqrt{1+f^2}\bigr)<0,
\end{equation*}
a contradiction. Hence $f'<0$ and $f<0$ for $r>0$.

Suppose the maximal radius $R$ is finite. Put $v=-f'>0$. Since
\begin{equation*}
 W=\sqrt{1+v^2+(f+rv)^2}\le 1-f+v\sqrt{1+r^2},
\end{equation*}
equation \eqref{eq:profile} gives
\begin{equation*}
 v'\le\frac{W^2}{1+r^2+f^2}
 \left[n(1-2f)-\left(nr+\frac{n-2}{r}-n\sqrt{1+r^2}\right)v\right].
\end{equation*}
Here we use $n\ge4$. For every $r>0$,
\begin{equation*}
 \left(nr+\frac{n-2}{r}\right)^2-n^2(1+r^2)
 =n(n-4)+\frac{(n-2)^2}{r^2}>0 .
\end{equation*}
Thus $nr+(n-2)/r-n\sqrt{1+r^2}$ has a positive minimum $c$ on
$[R/2,R]$. Choose $K>2n/c$ so large that $v<K(1-f)$ at $R/2$.
At a first point of equality we would have
\begin{equation*}
 v'\le\frac{W^2}{1+r^2+f^2}\bigl[n(1-2f)-cK(1-f)\bigr]<0,
 \qquad \bigl(K(1-f)\bigr)'=Kv>0 .
\end{equation*}
Hence $(1-f)'=v\le K(1-f)$ on $[R/2,R)$. Integrating gives
\begin{equation*}
 1-f(r)\le \bigl(1-f(R/2)\bigr)e^{K(r-R/2)} .
\end{equation*}
Both $f$ and $f'$ stay bounded, so \eqref{eq:profile} extends the
solution past $R$. This contradiction proves that the graph is
defined for all $(y,z)\in\RR^{n-1}\times(0,\infty)$.
\end{proof}

\newcommand{\etalchar}[1]{$^{#1}$}
\providecommand{\bysame}{\leavevmode\hbox to3em{\hrulefill}\thinspace}


\begin{thebibliography}{CCM{\etalchar{+}}26}

\bibitem[BB00]{BB}
J.~L. Barbosa and P.~B{\'e}rard, \emph{Eigenvalue and \textquotedblleft
  twisted\textquotedblright{} eigenvalue problems, applications to {CMC}
  surfaces}, J. Math. Pures Appl. (9) \textbf{79} (2000), no.~5, 427--450.

\bibitem[BC14]{BC}
P.~B{\'e}rard and P.~Castillon, \emph{Inverse spectral positivity for
  surfaces}, Rev. Mat. Iberoam. \textbf{30} (2014), 1237--1264.

\bibitem[BDGG69]{BDG}
E.~Bombieri, E.~De~Giorgi, and E.~Giusti, \emph{Minimal cones and the
  {Bernstein} problem}, Invent. Math. \textbf{7} (1969), 243--268.

\bibitem[CCM{\etalchar{+}}26]{CCMMR}
X.~Cabr\'e, G.~Catino, L.~Mari, P.~Mastrolia, and A.~Roncoroni, \emph{{Gradient
  estimates for the Green kernel under spectral Ricci bounds, and the stable
  Bernstein theorem in $\mathbb R^4$}}, 2026, \arxiv{2604.14393}.

\bibitem[Che06]{Cheng}
X.~Cheng, \emph{{On constant mean curvature hypersurfaces with finite index}},
  Arch. Math. (Basel) \textbf{86} (2006), 365--374.

\bibitem[Cho26]{Chodosh}
O.~Chodosh, \emph{Minimal surfaces and comparison geometry}, Proceedings of the
  International Congress of Mathematicians 2026, vol.~4, SIAM, 2026,
  pp.~82--102.

\bibitem[CL23]{CLAnisotropic}
O.~Chodosh and C.~Li, \emph{{Stable anisotropic minimal hypersurfaces in
  $\mathbb R^4$}}, Forum Math. Pi \textbf{11} (2023), e3, 22~pp.

\bibitem[CL24]{CL}
\bysame, \emph{{Stable minimal hypersurfaces in $\mathbb R^4$}}, Acta Math.
  \textbf{233} (2024), 1--31.

\bibitem[CLMS26]{CLMS}
O.~Chodosh, C.~Li, P.~Minter, and D.~Stryker, \emph{{Stable minimal
  hypersurfaces in $\mathbb R^5$}}, Ann. of Math. (2) \textbf{204} (2026),
  423--453.

\bibitem[CM26]{Case}
J.~S. Case and D.~Mengesha, \emph{The sharp {$L^2$}-{Michael}--{Simon}
  inequality}, 2026, preprint, \arxiv{2610.12309}.

\bibitem[CMR24]{CMR}
G.~Catino, P.~Mastrolia, and A.~Roncoroni, \emph{{Two rigidity results for
  stable minimal hypersurfaces}}, Geom. Funct. Anal. \textbf{34} (2024), 1--18.

\bibitem[CY75]{CY}
S.-Y. Cheng and S.-T. Yau, \emph{Differential equations on {Riemannian}
  manifolds and their geometric applications}, Comm. Pure Appl. Math.
  \textbf{28} (1975), 333--354.

\bibitem[dCL83]{CarmoLawson}
M.~P. do~Carmo and H.~B. Lawson, Jr., \emph{On Alexandrov--Bernstein
  theorems in hyperbolic space}, Duke Math. J. \textbf{50} (1983),
  no.~4, 995--1003.

\bibitem[dCP79]{CarmoPeng}
M.~P. do~Carmo and C.~K. Peng, \emph{{Stable complete minimal surfaces in
  $\mathbb R^3$ are planes}}, Bull. Amer. Math. Soc. (N.S.) \textbf{1} (1979),
  903--906.

\bibitem[Den11]{Deng}
Q.~Deng, \emph{Complete hypersurfaces with constant mean curvature and finite
  index in hyperbolic spaces}, Acta Math. Sci. Ser. B (Engl. Ed.) \textbf{31}
  (2011), 353--360.

\bibitem[dS87]{Silveira}
A.~M. da~Silveira, \emph{{Stability of complete noncompact surfaces with
  constant mean curvature}}, Math. Ann. \textbf{277} (1987), 629--638.

\bibitem[FCS80]{FCS}
D.~Fischer-Colbrie and R.~Schoen, \emph{{The structure of complete stable
  minimal surfaces in $3$-manifolds of nonnegative scalar curvature}}, Comm.
  Pure Appl. Math. \textbf{33} (1980), 199--211.

\bibitem[Fre96]{Frensel}
K.~R. Frensel, \emph{Stable complete surfaces with constant mean curvature},
  Bol. Soc. Brasil. Mat. (N.S.) \textbf{27} (1996), no.~2, 129--144.

\bibitem[GMM26]{Gaia}
F.~Gaia, R.~Mazzeo, and I.~Miranda, \emph{Stable constant mean curvature
  hypersurfaces in {$\mathbb H^n$}}, 2026, \arxiv{2609.34283}.

\bibitem[GT01]{GT}
D.~Gilbarg and N.~S. Trudinger, \emph{{Elliptic Partial Differential Equations
  of Second Order}}, Classics in Mathematics, Springer, Berlin, 2001.

\bibitem[HLW26]{HLW}
H.~Hong, H.~Li, and G.~Wang, \emph{{The stable Bernstein theorem in $\mathbb
  R^7$}}, 2026, \arxiv{2609.15720}.

\bibitem[Hon25]{Hong}
H.~Hong, \emph{{CMC} hypersurface with finite index in hyperbolic space
  {$\mathbb H^4$}}, Adv. Math. \textbf{478} (2025), Paper No. 110408.

\bibitem[HS85]{HardtSimon}
R.~Hardt and L.~Simon, \emph{Area minimizing hypersurfaces with isolated
  singularities}, J. Reine Angew. Math. \textbf{362} (1985), 102--129.

\bibitem[HW26]{HW}
H.~Hong and G.~Wang, \emph{{Mixed radial volume comparison under spectral Ricci
  bounds}}, 2026, \arxiv{2609.02430}.

\bibitem[Lyn26]{Lynch}
S.~Lynch, \emph{{The Cheng--Yau gradient estimate for Jacobi fields}}, 2026,
  \arxiv{2611.12758}.

\bibitem[Maz24]{Mazet}
L.~Mazet, \emph{{Stable minimal hypersurfaces in $\mathbb R^6$}}, 2024,
  \arxiv{2405.14676}.

\bibitem[Mir26]{Miranda}
I.~Miranda, \emph{{Finite index constant mean curvature hypersurfaces in low
  dimensions}}, 2026, \arxiv{2604.06141}.

\bibitem[MS73]{MS}
J.~H. Michael and L.~M. Simon, \emph{{Sobolev and mean-value inequalities on
  generalized submanifolds of $\mathbb R^n$}}, Comm. Pure Appl. Math.
  \textbf{26} (1973), 361--379.

\bibitem[Pog81]{Pogorelov}
A.~V. Pogorelov, \emph{{On the stability of minimal surfaces}}, Dokl. Akad.
  Nauk SSSR \textbf{260} (1981), no.~2, 293--295, in Russian.

\bibitem[Sim83]{Simon}
L.~Simon, \emph{{Lectures on Geometric Measure Theory}}, Proceedings of the
  Centre for Mathematical Analysis, Australian National University, vol.~3,
  Australian National University, Canberra, 1983.

\bibitem[Wan26a]{WangIndex}
Z.~Wang, \emph{Finite index constant mean curvature hypersurfaces in space
  forms of dimension at most seven}, 2026, \arxiv{2609.19120}.

\bibitem[Wan26b]{Wang}
\bysame, \emph{Strongly stable {CMC}-one hypersurfaces in every hyperbolic
  space of dimension at least four}, 2026, \arxiv{2609.22059}.

\end{thebibliography}
\end{document}